\documentclass{amsart}
\usepackage{amsmath,amsthm,amssymb,amsfonts,amscd}
\usepackage{mathrsfs}
\usepackage{bbding}
\usepackage{graphicx,latexsym}
\usepackage{hyperref}
\usepackage{geometry}
\usepackage{color}
\usepackage{xcolor}
\usepackage[english]{babel}
\usepackage{mathtools}

\hypersetup{
    colorlinks,
    linkcolor={red!50!black},
    citecolor={blue!50!black},
    urlcolor={blue!80!black}
}

\numberwithin{equation}{section}

\theoremstyle{plain}
\newtheorem{theorem}[equation]{Theorem}
\newtheorem*{theorem*}{Theorem}
\newtheorem{lemma}[equation]{Lemma}

\theoremstyle{definition}

\theoremstyle{remark}
\newtheorem{remark}[equation]{Remark}

\renewcommand{\Re}{\operatorname{Re}}

\newcommand{\sym}{\operatorname{sym}}

\renewcommand{\mod}{\operatorname{mod}\,}

\renewcommand{\b}{\beta}

\begin{document}

\title{Twisted moment of symmetric square $L$-functions of level $p^2$}
\author{Zhiwei Liu}
\address{Data Science Institute \\ Shandong University \\ Jinan \\Shandong 250100 \\China}
\email{zwliu@mail.sdu.edu.cn}
\thanks{This work was supported by the Key R\&D Program of Shandong Province, China (Nos. 2026CXPT038 and 2026ZLYS01).}

\begin{abstract}
In this paper, we establish an asymptotic formula of the twisted first moment of $L(1/2,\sym^2f)$ for cusp forms $f$ of fixed weight, level $p^2$ in the level aspect with a power-saving error term which depends on the twisted length $l$. Moreover, when $l=1$, we get an error term of size $O(p^{-3/2})$.
\end{abstract}

\date{\today}
\maketitle
\setcounter{tocdepth}{1}

\section{Introduction} \label{sec:intr}
 Estimating moments of families of $L$-functions is an important problem in analytic number theory. There are conjectures on the asymptotic behavior of $r$-power moments of $L$-functions which can be obtained for any positive integer $r$ using  the random matrix theory \cite{keatingsnaith2000},the theory of multiple Dirichlet series \cite{DGHJ2003} or
the recipe in \cite{KeatingSnaith2005}.

While proving asymptotic formulas for large $r$ is generally difficult, for some families even the second moment remains out of reach. One such family is the symmetric square $L$-functions associated to modular forms in the level aspect. Iwaniec and Michel \cite{iwaniecmichel2001} established a sharp upper bound for the second moment in the case of squarefree level and trivial nebentypus, but an asymptotic formula remains unknown. In this paper we study the twisted first moment of symmetric square $L$-functions with modular forms of level $p^2$ where $p$ is an odd prime.

Let $k\geq1$ be an integer and $S_{2k}(N)$ be the space of holomorphic cusp form of weight $2k$ and level $N$. Let $H_{2k}^*(N)$ be a normalized orthogonal Hecke basis of the primitive new forms of level $N$ and weight $2k$. Hence each $f\in H_{2k}^{*}$ has the following Fourier expansion $$f(z)=\sum_{n\geq1}\lambda_f(n)n^{\frac{2k-1}{2}}e(nz),\quad \lambda_f(1)=1.$$ 
As in \cite{iwaniecmichel2001}, for $\Re s>1$ we define the symmetric square $L$-function by
\begin{equation}\label{def of sym}
    L(\sym^2 f,s):=\zeta^N(2s)\sum_{n \geq 1}\frac{\lambda_f(n^2)}{n^{s}},
\end{equation}
where $\zeta^N(2s):=\prod_{p\nmid N}(1-p^{-2s})^{-1}$.

Let
\begin{align}
        \mathrm{MT}(l):=\frac{1}{2\sqrt{l}}\left(-2\log l-3\log 2\pi +\frac{\pi}{2}+3\gamma+\psi\left(k-\frac{1}{4}\right)+\psi\left(k+\frac{1}{4}\right)\right),
\end{align}
where $\gamma$ is the Euler constant and $\psi(s)$ is the digamma function and 
$$\omega_f=\frac{\Gamma(2k-1)}{(4\pi)^{2k-1}\left \langle  f,f\right \rangle_{N} }$$
be the harmonic weight. Our main result is as follows.
\begin{theorem}\label{main thm}
 Let $N=p^2$ where $p$ is an odd prime, $l$ be an integer such that $(l,p)=1$ and $2<2k<12$ be fixed. Then we have 
\begin{equation}
\begin{aligned}
\sum_{f\in H^{*}_{2k}(N)} \omega_f \lambda_f(l^2) L(1/2, \sym^2 f)
&= \left(1 - \frac{1}{p-p^{-1}}\right)\left( \frac{\log p}{\sqrt{l}} + \left(1 - \frac{1}{p}\right) \mathrm{MT}(l) \right) + O\left( \frac{l^{1/2+2\theta+\varepsilon}}{p^{3/2}} \right),
\end{aligned}
\end{equation}
where $\theta=1/6$.
\end{theorem}
\begin{remark}
Taking $l=1$ in Theorem \ref{main thm}, we obtain an error term of size $O(p^{-3/2})$, which is smaller than the square-root cancellation predicted by standard conjectures. This phenomenon is nonetheless consistent with the observations in \cite{balkanova2025}.
\end{remark}
\begin{remark}
    The condition $2k<12$ is technical which allows us to avoid the treatment of oldforms. Let us analyze for which $l$ our estimate on the error term is less than the main term. Denote $\mathcal{L}(\theta)$ the largest twist length. Comparing the error term with the natural size $l^{-1/2}\log p$ of the main term, we obtain
    \begin{align*}
        \mathcal{L}(\theta)=p^{\frac{3}{2(1+2\theta)}-\varepsilon},\quad \mathcal{L}\left(\frac{1}{6}\right)=p^{9/8-\varepsilon},\quad \mathcal{L}\left(0\right)=p^{3/2-\varepsilon}.
    \end{align*}
    Thus unconditionally, the largest twist length is $p^{9/8-\varepsilon}$ and assuming the Lindel\'of hypothesis for Dirichlet $L$-functions yields $p^{3/2-\varepsilon}$.
\end{remark}

Moments of symmetric square $L$-functions in the level aspect have attracted considerable attention. Blomer \cite{blomer2008} established asymptotic formulas for the twisted first and second moments for forms of squarefree level and non-trivial nebentypus; these results were later generalized by Sun \cite{sun2014}. Balkanova \cite{balkanova2025} studied the twisted first moment in the depth aspect, focusing on the case where the level is a prime power $p^{\nu}$ with $\nu \neq 2$, and was particularly interested in the behavior of the moment as $\nu \to \infty$. The case $\nu = 2$ was left open in her work due to an additional technical difficulty: when applying the Petersson trace formula for level $p^2$, the coprimality condition $(n, p) = 1$ in the lower-level $p$-term cannot be removed in the same way as for $\nu \neq 2$. Our main result resolves this remaining case and thus completes the picture for all $\nu \ge 1$.

In the weight aspect, there are also numerous results; see, for example, \cite{khan2010, BF2017, balkanova2018ant, Ng2017, Liu2018}.

\subsection{Sketch of proof}
In order to prove Theorem \ref{main thm}, we essentially follow the method of \cite{balkanova2025}. We start with
\begin{align*}
    \sum_{f\in H_{2k}^{*}(N)}\omega_f\lambda_{f}(l^2)L(s,\sym^2 f)=S_1-\frac{1}{p-p^{-1}}S_2,
\end{align*}
where $S_1$ and $S_2$ are the level $p^2$ part and the level $p$ part respectively due to the Petersson trace by Rouymi. However, for 
\begin{align*}
    S_2=\frac{\zeta^{N}(2s)}{l^s}+2\pi i^{2k}\zeta^{N}(2s)\sum_{\substack{n=1\\(n,p)=1}}^{\infty}\frac{1}{n^s}\sum_{q\equiv0\ (\mod p)}\frac{S(l^2,n^2;q)}{q}J_{2k-1}\left(\frac{4\pi ln}{q}\right),
\end{align*}
we cannot remove the coprimality condition using Lemma \ref{kloosterman}. This is the main difference from the situation treated by Balkanova \cite{balkanova2025}. After applying the Mellin--Barnes representation for the Bessel function and separating arithmetic part, one finds that that the $n$-sum is essentially a Hurwitz zeta-function which can not be written as an Euler product. We therefore decompose the $n$-sum into two parts via
\begin{align*}
    \sum_{\substack{n=1\\(n,p)=1}}^{\infty}f(n)=\sum_{n=1}^{\infty}f(n)-\sum_{n=1}^{\infty}f(np).
\end{align*}

Next, we move the line of integration to the left and pick up a pole when the Lerch zeta-function degenerates to Hurwitz zeta-function. For $q$-sum, we arrive at
\begin{align*}
     \sum_{q=1}^{\infty}\frac{1}{(pq)^{1+s}}\sum_{c\ (\mod pq)}S(l^2,c^2p^2;pq)e\left(\frac{nc}{pq}\right).
\end{align*}
To extract the information at $p$, we apply the Chinese remainder theorem and the twisted multiplicativity of Kloosterman sums, leading to Lemma \ref{L series of q sum}. For the remaining part, we express it in terms of Gauss hypergeometric functions and establish an exact formula for $T_2$ in Lemma \ref{T2 four parts}. We then estimate the arithmetic part using a subconvexity bound for the Zagier $L$-function and the analytic part via upper bounds for the special functions $\Psi_k$ and $\Phi_k$, which yields an estimate for $T_2$. For $S_1$ and $T_1$, we rely on the results of Balkanova for the level $p^2$ and level $p$ parts, respectively. Putting everything together completes the proof of Theorem \ref{main thm}.

\subsection{Structure of the paper}
The rest of the paper is organized as follows. In \S \ref{Preliminaries}, we review basic facts about primitive forms, symmetric square $L$-functions, and some results on Zagier $L$-functions, which are essentially local computations at the prime $p$. In \S \ref{first step}, we begin the proof by applying the trace formula. In \S \ref{Treatment of T_2}, we evaluate $T_2$ and obtain an upper bound. In \S \ref{Estimation of S_1 and T_1}, we recall some known results for $S_1$ and $T_1$. Finally, in \S \ref{Proof of main Theorem}, we combine all the estimates and complete the proof.

\section{Preliminaries}\label{Preliminaries}
In this section, we set up notations and review some preparatory results to be used later. Let $e(x)=\exp(2\pi i x)$. The classical Kloosterman sum is defined by
$$S(m,n;c)=\sum_{\substack{a\ (\mod c)\\(a,c)=1}}e\left(\frac{am+\bar{a}n}{c}\right),\quad a\bar{a}\equiv 1 (\mod c).
$$
\subsection{Primitive forms and the Petersson trace formula}

Let $k\geq1$ be an integer and we assume that $2k<12$. Let $S_{2k}(N)$ be the space of holomorphic cusp form of weight $2k$ and level $N$. It is a finite-dimensional Hilbert space with respect to the Petersson inner product
$$\left \langle f,g \right \rangle_{N}=\int_{\Gamma_0(N)\backslash \mathbb{H}}f(z)\bar{g}(z)y^{2k-2}dxdy. 
$$

For $f\in H_{2k}^*(N)$ the coefficients $\lambda_f(n)$ satisfy the Hecke relation
\begin{equation}
    \lambda_f(m)\lambda_f(n)=\sum_{\substack{d\mid (m,n)\\(d,N)=1}}\lambda_f(\frac{mn}{d^2}).
\end{equation}

Let 
$$\Delta_{2k,N}(l,n):= \delta_{l,n}+2\pi i^{2k}\sum_{\substack{c\geq 1\\c\equiv 0 (\mod N)}}\frac{S(l,n;c)}{c}J_{2k-1}\left(\frac{4\pi\sqrt{ln}}{c}\right),
$$
 where $J_v(x)$ denotes a Bessel function of the first kind.

In the case $N=p$, since $2k< 12$, by Atkin--Lehner theory (see \cite{AL1970} or \cite[Ch.14]{ik2004}), there is no oldform. Thus we have the following Petersson's trace formula:
$$\sum_{f\in H_{2k}^*(N)}\omega_f\lambda_f(l)\lambda_f(n)=\Delta_{2k,N}(l,n).
$$

In the case $N=p^{2}$, we will need the following equality due to Rouymi:
\begin{theorem}\cite[Remark 4]{rouymi}
\begin{equation}\label{traceformula}
\sum_{f\in H_{2k}^*(N)}\omega_f\lambda_f(l)\lambda_f(n)=\begin{dcases}
   \Delta_{2k,N}(l,n)-\frac{\Delta_{2k,N/p}(l,n)}{p-p^{-1}}&\text{ if }(N,nl)=1, \\
   0 &\text{ if } (N,nl)>1.
\end{dcases}
\end{equation}
\end{theorem}
We also need the following result to deal with the coprime condition.
\begin{lemma}\cite[Lemma A.12]{royer2001}\label{kloosterman}
Let $m,n,c$ be three strictly positive integers and $p$ be a prime number. Suppose $p^2\mid c$, $p\mid m$ and $p\nmid n$. Then $S(m,n;c)=0$.
\end{lemma}

\subsection{Lerch zeta-function}
The Lerch zeta-function with parameters $\alpha$, $\beta\in \mathbb{R}$ is defined by 
\begin{equation}
 \zeta(\alpha,\beta;s)=\sum_{n+\alpha>0}\frac{e(n\beta)}{(n+\alpha)^s}
\end{equation}
for $\Re s >1$. 
Note that when $\beta$ is integral, it is reduced to the Hurwitz zeta function 
\begin{align}\label{2eq: Hurwitz}
	\zeta (s, \alpha) = \sum_{n+\alpha>0}  \frac {1} {(n+\alpha)^{s}}.
\end{align}
It is well-known that $\zeta(\alpha,\beta,s)$ has analytic continuation on the entire complex plane except for a simple pole at $s=1$ of residue $1$ in the case of Hurwitz $ \zeta (s, \alpha)$. We have the following functional equation, see \cite{Lerch}: 
\begin{align}\label{fe of Lerch}
    \zeta(\alpha , 0 ;s)=\frac{\Gamma(1-s)}{(2\pi)^{1-s}}\left\{e\left(\frac{s-1}{4}\right)\zeta(0,\alpha,1-s)+e\left(\frac{1-s}{4}\right)\zeta(0,-\alpha,1-s)\right\}.
\end{align}
Moreover, the Riemann zeta-function $\zeta(s)$ satisfies the functional equation
\begin{equation}\label{fe of Riemann zeta}
    \zeta(s)=2(2\pi)^{s-1}\sin\left(\frac{\pi s}{2}\right)\Gamma(1-s)\zeta(1-s) \quad (s\ne 0,1).
\end{equation}

\subsection{Some results on Zagier $L$-functions}
As in \cite{SM2013,Zagier1976}, for $\Re s >1$, we define the following $L$-series
$$\mathscr{L}_n(s)=\frac{\zeta(2s)}{\zeta(s)}\sum_{q=1}^{\infty}\frac{\rho_q(n)}{q^s}=\zeta(2s)\sum_{q=1}^{\infty}\frac{\nu_q(n)}{q^s},
$$
where $\rho_q(n):= \# \left \{ x\ (\mod 2q):x^2\equiv n\ (\mod 4q) \right \} $ and $\nu_q(n):=\sum_{q_2q_3=q}\mu(q_2)\rho_{q_3}(n)$.
For fixed $n$, $\rho_q(n)$ and $\nu_q(n)$ are multiplicative in $q$.
We need the following bound for $\mathscr{L}_d(\frac{1}{2})$.
\begin{lemma}\cite[Lemma 4.2]{balkanova2018ant}
Assume that $d\ne 0$. For any $\varepsilon>0$, we have
\begin{equation}
\mathscr{L}_d(\frac{1}{2}) \ll d^{\theta+\varepsilon},
\end{equation}
where $\theta=\frac{1}{6}$.
Assume the Lindel\"of hypothesis for Dirichlet $L$-functions, then
\begin{equation}
    \mathscr{L}_d(\frac{1}{2}) \ll d^{\varepsilon}.
\end{equation}
\end{lemma}

Let 
$$\mathscr{L}_n^{p}(s):=\zeta(2s)\sum_{\substack{q=1\\(q,p)=1}}\frac{\nu_q(n)}{q^s}=\frac{\zeta(2s)}{\zeta^{p}(s)}\sum_{\substack{q=1\\(q,p)=1}}\frac{\rho_q(n)}{q^s}
$$
denote the $\mathscr{L}_n(s)$ with the Euler factor at $p$ of the series part removed. Notice that 
\begin{align}\label{def of Lp}
\mathscr{L}_{n}^p(s)=\mathscr{L}_{n}(s)\left(\sum_{\gamma \geq 0}\frac{\nu_{p^{\gamma}}(n)}{p^{\gamma s}}\right)^{-1}.
\end{align}
We will need the following lemmas which are local calculations at $p$.

\begin{lemma}\label{lemma for rho}\cite[Lemma 3.1]{balkanova2025}
Let $n=p^{\alpha}n_1$ and $(n_1,p)=1$. Then the following equality holds for $\alpha=0$:
    \begin{equation}
        \sum_{\gamma \geq 0}\frac{\rho_{p^{\gamma}}(n)}{p^{\gamma s}}=\frac{1+(n/p)p^{-s}}{1-p^{-s}}.
    \end{equation}
    The following equality holds for $\alpha=2m$:
     \begin{equation}
        \sum_{\gamma \geq 0}\frac{\rho_{p^{\gamma}}(n)}{p^{\gamma/2 }}=m+1+\frac{m}{\sqrt{p}}+\frac{1+(n_1/p)}{\sqrt{p}-1}.
    \end{equation}
    The following equality holds for $\alpha=2m+1$:
     \begin{equation}
        \sum_{\gamma \geq 0}\frac{\rho_{p^{\gamma}}(n)}{p^{\gamma/2 }}=(m+1)\left(1+\frac{1}{\sqrt{p}}\right).
    \end{equation}
\end{lemma}
\begin{lemma}\label{relation between rho and nu}\cite[Lemma 3.2]{balkanova2025}
    Let $n=p^{\alpha}n_1$ and $(n_1,p)=1$.Then
    \begin{equation}
        \sum_{\gamma \geq 0}\frac{\nu_{p^{\gamma}}(n)}{p^{\gamma s}}=\left(1-\frac{1}{p^s}\right)\sum_{\gamma \geq 0}\frac{\rho_{p^{\gamma}}(n)}{p^{\gamma s}}
    \end{equation}
     and 
\begin{equation}
        \sum_{\gamma \geq 1}\frac{\nu_{p^{\gamma}}(n)}{p^{\gamma s}}=\left(1-\frac{1}{p^s}\right)\sum_{\gamma \geq 0}\frac{\rho_{p^{\gamma}}(n)}{p^{\gamma s}}-1.
\end{equation}
\end{lemma}

Combining Lemma \ref{lemma for rho} and Lemma \ref{relation between rho and nu}, we get the following identity for sum over $\nu_{p^{\gamma}}(n)$.

\begin{lemma}\label{pplace}
 We have
    \begin{equation}\label{nu at n=0}
        \sum_{\gamma\geq 0}\frac{\nu_{p^{\gamma}}(0)}{p^{\gamma s}}=\left ( 1-\frac{1}{p^s} \right ) \sum_{\gamma\geq 0}\frac{p^{\left [   \gamma/2\right ]}}{p^{\gamma s}}=\frac{1-p^{-2s}}{1-p^{1-2s}}.
    \end{equation}
    Let $n=p^{\alpha}n_1$ and $(n_1,p)=1$, then for $\alpha=0$
    \begin{equation}
        \sum_{\gamma\geq 0}\frac{\nu_{p^{\gamma}}(n)}{p^{\gamma s}}=\left ( 1-\frac{1}{p^s} \right ) \sum_{\gamma\geq 0}\frac{\rho_{p^{\gamma}}(n)}{p^{\gamma s}}=1+(n/p)p^{-s}.
    \end{equation}
    For $\alpha=2m$, we have
    \begin{equation}\label{aeven}
        \sum_{\gamma\geq 0}\frac{\nu_{p^{\gamma}}(n)}{p^{\gamma /2}}=\left ( 1-\frac{1}{p^{1/2}} \right ) \sum_{\gamma\geq 0}\frac{\rho_{p^{\gamma}}(n)}{p^{\gamma /2}}=\left ( 1-\frac{1}{\sqrt{p}} \right )\left ( m+1+\frac{m}{\sqrt{p}}+\frac{1+(n_1/p)}{\sqrt{p}-1} \right ).
    \end{equation}
     For $\alpha=2m+1$, we have
    \begin{equation}
        \sum_{\gamma\geq 0}\frac{\nu_{p^{\gamma}}(n)}{p^{\gamma /2}}=\left ( 1-\frac{1}{\sqrt{p}} \right ) \sum_{\gamma\geq 0}\frac{\rho_{p^{\gamma}}(n)}{p^{\gamma /2}}=\left ( 1-\frac{1}{\sqrt{p}} \right )(m+1)\left ( 1+\frac{1}{\sqrt{p}} \right ).
        \end{equation}
\end{lemma}

\section{Applying the Petersson trace formula}\label{first step}
By definition \eqref{def of sym}, we have
\begin{align}\label{1}
    \sum_{f\in H_{2k}^{*}(N)}\omega_f\lambda_{f}(l^2)L(s,\sym^2 f)=\zeta ^{N}(2s)\sum_{n\geq 1}\frac{1}{n^s}\sum_{f\in H_{2k}^{*}(N)}\omega_f\lambda_f(l^2)\lambda_f(n^2).
\end{align}
Applying the Petersson's trace formula \eqref{traceformula}, the above expression splits into two parts:
\begin{align}\label{11}
S_1-\frac{1}{p-p^{-1}}S_2,
\end{align}
where
\begin{align*}
    S_1=\frac{\zeta^{N}(2s)}{l^s}+2\pi i^{2k}\zeta^{N}(2s)\sum_{\substack{n=1\\(n,p)=1}}^{\infty}\frac{1}{n^s}\sum_{q\equiv0\ (\mod p^2)}\frac{S(l^2,n^2;q)}{q}J_{2k-1}\left(\frac{4\pi ln}{q}\right),
\end{align*}
\begin{align*}
    S_2=\frac{\zeta^{N}(2s)}{l^s}+2\pi i^{2k}\zeta^{N}(2s)\sum_{\substack{n=1\\(n,p)=1}}^{\infty}\frac{1}{n^s}\sum_{q\equiv0\ (\mod p)}\frac{S(l^2,n^2;q)}{q}J_{2k-1}\left(\frac{4\pi ln}{q}\right).
\end{align*}
For $S_2$, the coprime condition can not be removed, we write $S_2=T_1-T_2$, where
\begin{align*}
    T_1=\frac{\zeta^{N}(2s)}{l^s}+2\pi i^{2k}\zeta^{N}(2s)\sum_{n=1}^{\infty}\frac{1}{n^s}\sum_{q\equiv0\ (\mod p)}\frac{S(l^2,n^2;q)}{q}J_{2k-1}\left(\frac{4\pi ln}{q}\right),
\end{align*}\begin{align*}
    T_2=2\pi i^{2k}\zeta^{N}(2s)\sum_{n=1}^{\infty}\frac{1}{(pn)^s}\sum_{q\geq1}\frac{S(l^2,n^2p^2;pq)}{pq}J_{2k-1}\left(\frac{4\pi ln}{q}\right).
\end{align*}

Here $T_1$ is the level $p$ expression already treated in \cite{balkanova2025}, while $T_2$ is the new correction term caused by the condition $(n,p)=1$. We will first deal with $T_2$.

\section{Treatment of $T_2$}\label{Treatment of T_2}
Throughout this section we assume $k\geq2$.
\subsection{Mellin inversion and separation of variables}

We first work in $3/2<\Re s<2k-1$. For $T_2$, by standard estimates of Kloosterman sum and the Bessel function, we can change the order of summation of $q$ and $n$. Using the Mellin--Barnes representation for the Bessel function, we get
\begin{align*}
    T_2=2\pi i^{2k}\zeta^{N}(2s)\sum_{q\geq1}\frac{1}{pq}\times\frac{1}{4\pi i}\int_{(\Delta)}\frac{\Gamma(k-\frac{1}{2}+\frac{1}{2}w)}{\Gamma(k+\frac{1}{2}-\frac{1}{2}w)}\sum_{n=1}^{\infty}\frac{S(l^2,n^2p^2;pq)}{p^sn^{w+s}}\left(\frac{q}{2\pi l}\right)^w dw,
\end{align*}
where $1-2k<\Delta<0$. As in \cite{balkanova2018ant}, to guarantee the absolute convergence of the integral over $w$ and the sums over $q,\ n$ we require that
\begin{align*}
    \max (1-2k,1-\Re s)< \Delta < -\frac{1}{2},
\end{align*}
which is true for $\Re s >\frac{3}{2}$.
Consider the $n$-sum, we have
\begin{align*}
    \sum_{n=1}^{\infty}\frac{S(l^2,n^2p^2;pq)}{n^{w+s}}=\sum_{c\ (\mod pq)}\sum_{n\equiv c\ (\mod pq)}\frac{S(l^2,c^2p^2;pq)}{n^{w+s}}&=\sum_{c\ (\mod pq)}S(l^2,c^2p^2;pq)\sum_{n=1}^{\infty}\frac{1}{(c+npq)^{w+s}}\\
    &=\sum_{c\ (\mod pq)}\frac{S(l^2,c^2p^2;pq)}{(pq)^{w+s}}\zeta\left(\frac{c}{pq},0;s+w\right).
\end{align*}
For all $c\ \mod pq$, the Lerch zeta function has a simple pole at $w=1-s$ with residue $1$. Then we move the line of integration to $\Delta_1:=-\Re s-\varepsilon$ and pick up a simple pole at $w=1-s$. We get
\begin{align*}
    T_2=&2\pi i^{2k}\zeta^{N}(2s)\frac{\Gamma(k-\frac{1}{2}s)}{\Gamma(k+\frac{1}{2}s)}\sum_{q\geq1}\sum_{c\ (\mod pq)}\frac{S(l^2,c^2p^2;pq)}{2p^{2+s}q^2}\left( \frac{q}{2\pi l}\right)^{1-s}\\
    &+2\pi i^{2k}\zeta^{N}(2s)\sum_{q\geq1}\frac{1}{p^{1+s}q}
    \frac{1}{4\pi i}\int_{(\Delta_1)}\frac{\Gamma(k-\frac{1}{2}+\frac{1}{2}w)}{\Gamma(k+\frac{1}{2}-\frac{1}{2}w)}\left( \frac{q}{2\pi l}\right)^{w}\sum_{c\ (\mod pq)}\frac{S(l^2,c^2p^2;pq)}{(pq)^{w+s}}\zeta\left(\frac{c}{pq},0;s+w\right)dw.
\end{align*}
Using functional equation, we have
\begin{align*}
    \sum_{c\ (\mod pq)} S(l^2,c^2p^2;pq)&\zeta\left(\frac{c}{pq},0;s+w\right)\\&=2(2\pi)^{s+w-1}\Gamma(1-s-w)\sin\left(\pi\frac{s+w}{2}\right)\sum_{c\ (\mod pq)} S(l^2,c^2p^2;pq)\zeta(0,\frac{c}{pq};1-s-w).
\end{align*}
 Then opening the Lerch zeta function, we have
 \begin{align}\label{T2afterfe}
     T_2&=\frac{(2\pi)^si^{2k}}{2pl^{1-s}} \zeta^{N}(2s)\frac{\Gamma(k-\frac{1}{2}s)}{\Gamma(k+\frac{1}{2}s)}\sum_{q\geq1}\sum_{c\ (\mod pq)}\frac{S(l^2,c^2p^2;pq)}{(pq)^{1+s}}+\frac{(2\pi)^{s} i^{2k}\zeta^{N}(2s)}{p^s}\sum_{n=1}^{\infty}\frac{1}{n^{1-s}}\sum_{q=1}^{\infty}\frac{1}{(pq)^{1+s}}\times \nonumber\\
     &\sum_{c\ (\mod pq)}S(l^2,c^2p^2;pq)e\left(\frac{nc}{pq}\right)\frac{1}{2\pi i}\int_{(\Delta_1)}\frac{\Gamma(k-\frac{1}{2}+\frac{1}{2}w)}{\Gamma(k+\frac{1}{2}-\frac{1}{2}w)}\left( \frac{n}{pl}\right)^{w}\Gamma(1-s-w)\sin\left(\pi\frac{s+w}{2}\right)dw.            
 \end{align}

Let
\begin{align*}
Q(n;s):=
\sum_{q\ge1}\frac1{(pq)^{1+s}}
\sum_{c\bmod pq}
S(l^2,c^2p^2;pq)
e\left(\frac{nc}{pq}\right).  
\end{align*}
Since $3/2<\Re s<2k-1$, we may choose $\eta>0$
sufficiently small such that
$$
1-2k<-\Re s-\eta<1-\Re s.
$$
The integrand in \eqref{T2afterfe} is holomorphic in the strip
$$
1-2k<\Re w<1-\Re s.
$$
Hence, by shifting the contour within this strip, we define
\begin{align*}
I(x):=\frac{1}{2\pi i}\int_{(\Delta_I)}
\frac{\Gamma\left(k-\frac12+\frac{w}{2}\right)}
{\Gamma\left(k+\frac12-\frac{w}{2}\right)}
\Gamma(1-s-w)
\sin\left(\frac{\pi(s+w)}{2}\right)x^wdw,  
\end{align*}
where
$$
1-2k<\Delta_I<1-\Re s.
$$

Then we have
\begin{align*}
    T_2=\frac{(2\pi)^si^{2k}}{2pl^{1-s}} \zeta^{N}(2s)\frac{\Gamma(k-\frac{1}{2}s)}{\Gamma(k+\frac{1}{2}s)}Q(0,s)+\frac{(2\pi)^{s} i^{2k}\zeta^{N}(2s)}{p^s}\sum_{n=1}^{\infty}\frac{Q(n,s)}{n^{1-s}}I\left(\frac{n}{pl}\right).
\end{align*}

 \subsection{Evaluation of $Q(n;s)$}

\begin{lemma}\label{L series of q sum}
     We have 
\begin{align}\label{sum over q}
Q(n;s)=
\begin{cases}
-\frac{1}{p^{s}\zeta(2s)}\mathscr{L}_{n^2-4p^2l^2}^{p}(s), & \text{if } p \mid n \\[4pt]
0, & \text{if } p \nmid n
\end{cases}  
\end{align}
 \end{lemma}
 \begin{proof}
 We need to calculate the left hand side of \eqref{sum over q} carefully to separate the information of $p$.

Let $q=p^{\alpha}q_1, \ (p,q_1)=1, \ \alpha\geq0$, then the twisted multiplicativity yields
$$S(l^2,p^2c^2;pq)=S(l^2\overline{q_1},p^2c^2\overline{q_1};p^{\alpha+1})S(l^2\overline{p^{\alpha+1}},p^2c^2\overline{p^{\alpha+1}};q_1).
$$

By Chinese remainder theorem, we can write $c\ (\mod pq)$ as $c\equiv c_1p^{\alpha+1}\overline{p^{\alpha+1}}+c_pq_1\overline{q_1}\ (\mod q_1p^{\alpha+1})$, where $c_1 \ (\mod q_1)$ and $c_p \ (\mod p^{\alpha+1})$.
Note that $c\equiv c_1\ (\mod q_1)$ and $c\equiv c_p\ (\mod p^{\alpha+1})$ the sum over $c\ (\mod pq)$ splits into two sums:
\begin{align*}
    &\sum_{c_1\ (\mod q_1)}\sum_{c_p\ (\mod p^{\alpha+1})}S(l^2\overline{q_1},p^2c_p^2\overline{q_1};p^{\alpha+1})S(l^2\overline{p^{\alpha+1}},p^2c_1^2\overline{p^{\alpha+1}};q_1)e\left(\frac{n(c_1p^{\alpha+1}\overline{p^{\alpha+1}}+c_pq_1\overline{q_1})}{q_1p^{\alpha+1}}\right)\\
    &=\sum_{c_1\ (\mod q_1)}S(l^2\overline{p^{\alpha+1}},p^2c_1^2\overline{p^{\alpha+1}};q_1)e\left(\frac{nc_1\overline{p^{\alpha+1}}}{q_1}\right)\sum_{c_p\ (\mod p^{\alpha+1})}S(l^2\overline{q_1},p^2c_p^2\overline{q_1};p^{\alpha+1})e\left(\frac{nc_p\overline{q_1}}{p^{\alpha+1}}\right).
\end{align*}

Denote
\begin{align*}
    \mathfrak{S}_{q_1}=\sum_{c_1\ (\mod q_1)}S(l^2\overline{p^{\alpha+1}},p^2c_1^2\overline{p^{\alpha+1}};q_1)e\left(\frac{nc_1\overline{p^{\alpha+1}}}{q_1}\right),
\end{align*}
and
\begin{align*}
    \mathfrak{S}_{p^{\alpha+1}}=\sum_{c_p\ (\mod p^{\alpha+1})}S(l^2\overline{q_1},p^2c_p^2\overline{q_1};p^{\alpha+1})e\left(\frac{nc_p\overline{q_1}}{p^{\alpha+1}}\right).
\end{align*}
For $\mathfrak{S}_{q_1}$, opening the Kloosterman sum, we see that
\begin{align*}
\mathfrak{S}_{q_1}= \sum_{c_1\ (\mod q_1)} \sum_{\substack{a\ (\mod q_1)\\(a,q_1)=1}}e\left(\frac{l^2\overline{p^{\alpha+1}}a+p^2c_1^2\overline{p^{\alpha+1}}\overline{a}+nc_1\overline{p^{\alpha+1}}}{q_1}\right).
\end{align*}
Since $(a,q_1)=1$, we can change the order of summation and sum over $c_1a$:
\begin{align*}
    \sum_{c_1\ (\mod q_1)} \sum_{\substack{a\ (\mod q_1)\\(a,q_1)=1}}e\left(\frac{\overline{p^{\alpha+1}}a(l^2+p^2c_1^2+nc_1)}{q_1}\right).
\end{align*}

Since $(p,q_1)=1$, we have the above is
\begin{align*}
    \sum_{c_1\ (\mod q_1)} &\sum_{\substack{a\ (\mod q_1)\\(a,q_1)=1}}e\left(\frac{a(l^2+p^2c_1^2+nc_1)}{q_1}\right)=\sum_{c_1\ (\mod q_1)}S(l^2+p^2c_1^2+nc_1,0;q_1)\\
    &=\sum_{c_1\ (\mod 
    q_1)}\sum_{\substack{bd=q_1\\b\mid l^2+p^2c_1^2+nc_1}}\mu(d)b=\sum_{bd=q_1}\mu(d)q_1\sum_{\substack{c_1\ (\mod b)\\b\mid l^2+p^2c_1^2+nc_1}}1.
\end{align*}
Note that $(b,p)=1$, we have
$$c_1^2p^2+nc_1+l^2\equiv0\ (\mod b)\Leftrightarrow (2p^2c_1+n)^2\equiv n^2-4p^2l^2\ (\mod 4b).
$$
The number of solutions to the congruence $c_1^2p^2+nc_1+l^2\equiv0\ (\mod b)$ in $c_1\mod b$ equals to half the number of solutions to the congruence $x^2\equiv D\ (\mod4b)$ in $x\ (\mod 4b)$ with $D=n^2-4p^2l^2$.

Recalling \eqref{def of Lp}, we get 
\begin{align}\label{q1 part}
    \mathfrak{S}_{q_1}=\sum_{bd=q_1}\mu(d)q_1\rho_{b}(n^2-4p^2l^2).
\end{align}

For $\mathfrak{S}_{p^{\alpha+1}}$, we have
\begin{align*}
    \mathfrak{S}_{p^{\alpha+1}}&=\sum_{c_p\ (\mod p^{\alpha+1})}\sum_{\substack{a \ (\mod p^{\alpha+1})\\(a,p)=1}}e\left(\frac{l^2\overline{q_1}a+p^2c_p^2\overline{q_1}\overline{a}+nc_p\overline{q_1}}{p^{\alpha+1}}\right)\\
    &=\sum_{c_p\ (\mod p^{\alpha+1})}\sum_{\substack{a \ (\mod p^{\alpha+1})\\(a,p)=1}}e\left(\frac{\overline{q_1}a(l^2+p^2c_p^2+nc_p)}{p^{\alpha+1}}\right)\\
    &=\sum_{c_p\ (\mod p^{\alpha+1})}S(l^2+p^2c_p^2+nc_p,0;p^{\alpha+1})\\&=\sum_{bd=p^{\alpha+1}}\mu(d)p^{\alpha+1}\sum_{\substack{c_b\ (\mod b)\\b\mid l^2+p^2c_b^2+nc_b}}1.
\end{align*}

Consider 
\begin{equation}\label{congruence mod p alpha+1}
l^2+p^2c_b^2+nc_b \equiv 0\ (\mod b),    
\end{equation} 
since $b\mid p^{\alpha+1}$, $b$ must be a power of $p$ or $b=1$.

If $b=p$, we have
\begin{equation}\label{congruence mod p}
l^2+p^2c_b^2+nc_b \equiv 0\ (\mod p)\ \Leftrightarrow \ nc_b\equiv-l^2\ (\mod p).   
\end{equation}
Since $(l,p)=1$, if $p \mid n$, then the congruence has no solution, the $c_b$-sum equals to zero; if $p \nmid n$, then the congruence \eqref{congruence mod p} has a unique solution, the $c_b$-sum equals to $1$.

For $b=p^a$($a\geq2$), if $p\mid n$, then the congruence has no solution, the $c_b$-sum equals to zero; if $p\nmid n$, by Hensel's Lemma, the congruence \eqref{congruence mod p alpha+1} has a unique solution.

If $b=1$, then the $c_b$-sum also equals to $1$.

Thus if $p\mid n$ and $\alpha=0$,
\begin{align*}
    \mathfrak{S}_{p}=\mu(1)p\cdot 0+\mu(p)p\cdot1=-p.
\end{align*}
If $p\mid n$ and $\alpha\geq 1$,
\begin{align*}
    \mathfrak{S}_{p^{\alpha+1}}=\mu(1)p^{\alpha+1}\cdot 0+\mu(p)p^{\alpha+1}\cdot0=0.
\end{align*}
If $p\nmid n$ and $\alpha=0$,
\begin{align*}
    \mathfrak{S}_{p}=\mu(1)p\cdot 1+\mu(p)p\cdot1=0.
\end{align*}
If $p\nmid n$ and $\alpha\geq 1$,
\begin{align*}
    \mathfrak{S}_{p^{\alpha+1}}=\mu(1)p^{\alpha+1}\cdot 1+\mu(p)p^{\alpha+1}\cdot1=0.
\end{align*}

Thus $\mathfrak{S}_{p^{\alpha+1}}$ equals to 
\begin{align}\label{p power part}
\begin{cases}
-p, & \text{if } \alpha = 0 \text{ and } p \mid n, \\
0, & \text{otherwise}.
\end{cases}  
\end{align}

Combining \eqref{q1 part} and \eqref{p power part}, we get 
\begin{align*}
     \text{LHS}=\sum_{\substack{q_1\geq 1\\(q_1,p)=1}}\sum_{\alpha \geq 0}\frac{\mathfrak{S}_{q_1}\mathfrak{S}_{p^{\alpha+1}}}{(q_1p^{\alpha+1})^{s+1}}=
     \begin{cases}
-\frac{1}{p^s}\sum_{\substack{q_1\geq 1\\(q_1,p)=1}}\frac{\nu_{q_1}(n^2-4p^2l^2)}{q_1^{s}} , & \text{if }  p \mid n, \\
0, & \text{otherwise},
\end{cases}  
\end{align*}
which yields the lemma.
 \end{proof}

\subsection{Exact formula for $T_2$}

Let 
\begin{equation}
    \Phi_k(s,x):=\frac{\Gamma(k-s/2)\Gamma(1-s/2-k)}{\Gamma(1/2)}{}_2F_1 \left(k-\frac{s}{2},1-\frac{s}{2}-k,\frac{1}{2};x\right)
\end{equation}
and
\begin{equation}
    \Psi_k(s,x):=x^k\frac{\Gamma(k-s/2)\Gamma(k+1/2-s/2)}{\Gamma(2k)}{}_2F_1 \left(k-\frac{s}{2},k+\frac{1-s}{2},2k;x\right),
\end{equation}
where ${}_2F_1$ is the Gauss hypergeometric function.

We have the following upper bound for $\Phi_k(s,x)$, $ \Psi_k(s,x)$.
\begin{lemma}\label{upperbound}\cite[Ch. 6]{balkanova2018ant}
    For fixed $k$, we have 
    \begin{equation}
        \Phi_k(1/2,x)\ll 1+\left|\log(1-x)\right|,
    \end{equation}
    and
    \begin{equation}
        \Psi_k(1/2,x)\ll x^{k}\left(1+\left|\log(1-x)\right|\right).
    \end{equation}
\end{lemma}
For $I$, we have the following lemmas.
\begin{lemma}\label{x>2}\cite[Lemma 5.2]{balkanova2018ant}
    If $x\geq2$, then 
    \begin{equation}
        I(x)=\frac{2^{2k}(-1)^k}{2^{s}\sqrt{\pi}}\cos\left (  \frac{\pi s}{2}\right )x^{1-2k}\frac{\Gamma(k-s/2)\Gamma(k+1/2-s/2)}{\Gamma(2k)}{}_2F_1 \left(k-\frac{s}{2},k+\frac{1-s}{2},2k;\frac{4}{x^2}\right)
    \end{equation}
\end{lemma}

\begin{lemma}\label{x=2}\cite[Lemma 5.3]{balkanova2018ant}
    \begin{equation}
        I(2)= \frac{2(-1)^k}{2^{s}\sqrt{\pi}}\cos\left (  \frac{\pi s}{2}\right )\frac{\Gamma(k-s/2)\Gamma(k+1/2-s/2)}{\Gamma(k+s/2)\Gamma(k-1/2+s/2)}\Gamma(s-\frac{1}{2}).
    \end{equation}
\end{lemma}

\begin{lemma}\label{x<2}\cite[Lemma 5.4]{balkanova2018ant}
If $x<2$, then
    \begin{equation}
        I(x)=\frac{(-1)^k}{\sqrt{\pi}}\sin\left (  \frac{\pi s}{2}\right )x^{1-s}\frac{\Gamma(k-s/2)\Gamma(1-k-s/2)}{\Gamma(\frac{1}{2})}{}_2F_1\left ( k-\frac{s}{2},1-\frac{s}{2}-k,\frac{1}{2};\frac{x^2}{4} \right ).
    \end{equation}
\end{lemma}

Recall \eqref{T2afterfe}, together with Lemma \ref{x>2}, Lemma \ref{x=2}, Lemma \ref{x<2}, we could write $T_2$ as four parts:
\begin{lemma}\label{T2 four parts}
We have
\begin{align*}
    T_2=f_{2,0}(s)+f_{2,>}(s)+f_{2,=}(s)+f_{2,<}(s),
\end{align*}
where
\begin{align*}
    f_{2,0}(s)=-\frac{(2\pi)^{s}i^{2k}}{2p^{1+s}l^{1-s}}\frac{\Gamma(k-s/2)}{\Gamma(k+s/2)}\frac{\zeta^{N}(2s)}{\zeta(2s)}\mathscr{L}_{-4p^2l^2}(s)\left(\sum_{\gamma \geq 0}\frac{\nu_{p^{\gamma}}(-4p^2l^2)}{p^{\gamma s}}\right)^{-1},
\end{align*}
\begin{align*}
    f_{2,>}(s)=-\frac{\pi^{s}\cos(\pi s/2)}{p^{1+2s}l\sqrt{\pi}}\sum_{\substack{n>2pl\\p \mid n}}\frac{\zeta^{N}(2s)}{\zeta(2s)}\mathscr{L}_{n^2-4p^2l^2}(s)\left(\sum_{\gamma \geq 0}\frac{\nu_{p^{\gamma}}(n^2-4p^2l^2)}{p^{\gamma s}}\right)^{-1}n^{s}\Psi_k\left ( s,\left ( \frac{2pl}{n} \right )^2  \right ),
\end{align*}
\begin{align*}
    f_{2,=}(s)=-\frac{(2\pi)^{s}}{p^{1+s}l^{1-s}\sqrt{\pi}}\cos\left (  \frac{\pi s}{2}\right )\frac{\Gamma(k-s/2)\Gamma(k+1/2-s/2)}{\Gamma(k+s/2)\Gamma(k-1/2+s/2)}\Gamma(s-\frac{1}{2})\frac{\zeta^{N}(2s)}{\zeta(2s)}\mathscr{L}_{0}(s)\left(\sum_{\gamma \geq 0}\frac{\nu_{p^{\gamma}}(0)}{p^{\gamma s}}\right)^{-1},
\end{align*}
and
\begin{align*}
    f_{2,<}(s)=-\frac{(2\pi)^s\sin(\pi s/2)}{p^{1+s}l^{1-s}\sqrt{\pi}}\sum_{\substack{n<2pl\\p \mid n}}\frac{\zeta^{N}(2s)}{\zeta(2s)}\mathscr{L}_{n^2-4p^2l^2}(s)\left(\sum_{\gamma \geq 0}\frac{\nu_{p^{\gamma}}(n^2-4p^2l^2)}{p^{\gamma s}}\right)^{-1}\Phi_k\left ( s,\left ( \frac{n}{2pl} \right )^2  \right ).
\end{align*}
\end{lemma}

\subsection{Estimation at the central point}

The above identity is initially valid for
$$
\frac{3}{2}<\Re s<2k-1.
$$
We continue it to a neighborhood of $s=1/2$.
For $D\neq0$, recall that
$$
\mathscr{L}_D(s)
=
\left(\sum_{\gamma\ge0}
\frac{\nu_{p^\gamma}(D)}{p^{\gamma s}}\right)
\mathscr{L}_D^p(s).
$$
If $\alpha=v_p(D)$, then the local calculation gives
$\nu_{p^\gamma}(D)=0$ for $\gamma>\alpha+1$.
Hence the local factor is a finite Dirichlet polynomial. The meromorphic continuation of $\mathscr{L}_D(s)$ gives that of
$\mathscr{L}_D^p(s)$. It follows that $f_{2,0}(s)$ is meromorphic near $s=1/2$.
Since $f_{2,<}(s)$ is a finite sum, it is also meromorphic there.
The meromorphic continuation of the infinite sum $f_{2,>}(s)$
follows from the same argument as in
\cite[Theorem 5.5]{balkanova2018ant}. The case $D=0$ occurs
only when $n=2pl$ and is isolated in $f_{2,=}(s)$, which is treated
explicitly below.
\begin{lemma}\label{=}
    The following identity holds:
    \begin{align}
        f_{2,=}(1/2)=\frac{\log p}{p^{3/2}l^{1/2}}.
    \end{align}
\end{lemma}
\begin{proof}
By definition and notice that $\mathscr{L}_{0}(s)=\zeta(2s-1)$, together with \eqref{nu at n=0}, we have
\begin{align*}
f_{2,=}(1/2+u)=-\frac{(2\pi)^{1/2+u}}{p^{3/2+u}l^{1/2-u}\sqrt{\pi}}\cos\left (  \frac{\pi (1+2u)}{4}\right )\frac{\Gamma(k-1/4-u/2)\Gamma(k+1/4-u/2)}{\Gamma(k+1/4+u/2)\Gamma(k-1/4+u/2)}\Gamma(u)\zeta(2u)(1-p^{-2u}).
\end{align*}
Apply \cite{Olver:2010:NIST}, we obtain
\begin{align*}
    \Gamma(u)\zeta(2u)=2^{2u}\pi^{2u}\frac{\Gamma(1-2u)}{\Gamma(1-u)}\zeta(1-2u),
\end{align*}
Thus 
\begin{align*}
    f_{2,=}(1/2+u)=-\frac{(2\pi)^{3u}\sqrt{2}}{p^{3/2+u}l^{1/2-u}}\cos\left (  \frac{\pi (1+2u)}{4}\right )\frac{\Gamma(1-2u)\Gamma(k-1/4-u/2)\Gamma(k+1/4-u/2)}{\Gamma(1-u)\Gamma(k+1/4+u/2)\Gamma(k-1/4+u/2)}\zeta(1-2u)(1-p^{-2u}).
\end{align*}
Expanding the zeta function in the Laurent series, we see that the zero of $1-p^{-2u}$ cancels the pole of $\zeta(1-2u)$ at $u=0$, together with $1-p^{-2u}=2u\log p+O(u^2)$, then   
\begin{align*}
    f_{2,=}(1/2)=\frac{\log p}{p^{3/2}l^{1/2}}.
\end{align*}
\end{proof}

 For $f_{2,0}$, notice that $p^2\mid\mid -4p^2l^2$, we could take $\alpha=2$ in \eqref{aeven} and get
\begin{align}\label{n=0}
    f_{2,0}\left(\frac{1}{2}\right)\ll \frac{1}{p^{3/2}l^{1/2}}\mathscr{L}_{-4p^2l^2}\left(\frac{1}{2}\right)\left ( 1-\frac{1}{\sqrt{p}} \right )^{-1}\left (2+\frac{1}{\sqrt{p}} \right )^{-1}\ll\frac{(pl)^{2\theta+2\varepsilon}}{p^{3/2}l^{1/2}}.
\end{align}

For $f_{2,<}$, we have $n<2pl$ and $p\mid n$, thus $v_p(n^2-4 p^2 l^2)\geq 2$. By Lemma \ref{pplace}, we see that
\begin{align*}
    \left(\sum_{\gamma \geq 0}\frac{\nu_{p^{\gamma}}(n^2-4p^2l^2)}{p^{\gamma /2}}\right)^{-1}\ll\left((1-1/\sqrt{p})(2+1/\sqrt{p})\right)^{-1}\ll 1.
\end{align*}
Together with Lemma \ref{upperbound}, we get
\begin{align}\label{<2}
    f_{2,<}\left(\frac{1}{2}\right)&\ll
\frac{1}{p^{3/2}\sqrt l}
\sum_{m<2l}\left|\mathscr{L}_{p^2(m^2-4l^2)}
\left(\frac{1}{2}\right)\right|\times
\left|\Phi_k\left(
\frac12,\left(\frac {m}{2l}\right)^2
\right)
\right| \\ \nonumber
&\ll
\frac{p^{2\theta+\varepsilon}}
{p^{3/2}\sqrt l}
\sum_{m<2l}
(4l^2-m^2)^{\theta+\varepsilon}
\left(1+
\left|\log\left(1-\frac{m^2}{4l^2}\right)\right|
\right)\\ \nonumber
&\ll \frac{p^{2\theta+\varepsilon}l^{1/2+2\theta+\varepsilon}}{p^{3/2}}
\end{align}

For $f_{2,>}$, by Lemma \ref{pplace}, we see that
\begin{align*}
    \left(\sum_{\gamma \geq 0}\frac{\nu_{p^{\gamma}}(n^2-4p^2l^2)}{p^{\gamma /2}}\right)^{-1}\ll 1.
\end{align*}
By Lemma \ref{upperbound}, we get
\begin{align}\label{>2}
    f_{2,>}\left(\frac{1}{2}\right)&\ll \frac{l^{2k+\varepsilon}p^{\varepsilon}}{p^{2}l}\sum_{\substack{n>2pl\\p\mid n}}\frac{(n^2-4 p^2l^2)^{\theta+\varepsilon}p^{2k}}{n^{2k-1/2}}
    \ll \frac{l^{2k+\varepsilon}p^{2\theta+\varepsilon}}{p^{3/2}l}\sum_{n_1>2l}\frac{(n_1^2-4l^2)^{\theta+\varepsilon}}{n_1^{2k-1/2}}\\\nonumber
    &\ll  \frac{l^{2k+\varepsilon}p^{2\theta+\varepsilon}}{p^{3/2}l}\sum_{2l<n_1\leq 3l}\frac{(n_1-2l)^{\theta+\varepsilon}l^{\theta+\varepsilon}}{l^{2k-1/2}}+\frac{l^{2k+\varepsilon}p^{2\theta+\varepsilon}}{p^{3/2}l}\sum_{n_1> 3l}\frac{(n_1)^{2\theta+\varepsilon}}{n_1^{2k-1/2}}\ll \frac{l^{1/2+2\theta+\varepsilon}p^{\varepsilon}}{p^{3/2-2\theta}}.
\end{align}
By \eqref{<2}, \eqref{n=0}, \eqref{>2}, Lemma \ref{=} and Lemma \ref{T2 four parts}, we deduce that
\begin{align}\label{upperbound of T2}
    T_2\ll \frac{l^{1/2+2\theta+\varepsilon}p^{\varepsilon}}{p^{3/2-2\theta}}.
\end{align}

\section{Known estimates for $S_1$ and $T_1$}\label{Estimation of S_1 and T_1}
In this section, we review some results on $S_1$ and $T_1$ obtained in \cite{balkanova2025}. 
For $N=p^{\nu}$ and $\nu\geq 1$, let
\begin{align*}
    L_{n}^{N}(s):=\frac{\zeta^N(2s)}{\zeta(2s)}\mathscr{L}_{n}(s)\sum_{\gamma\geq \nu}\frac{\nu_{p^{\gamma}}(n)}{p^{\gamma s}}\left(\sum_{\gamma\geq 0}\frac{\nu_{p^{\gamma}}(n)}{p^{\gamma s}}\right)^{-1}.
\end{align*}
Let
\begin{align*}
    \Sigma_0(l,N,s)=\frac{\zeta^{N}(2s)}{l^s}+\frac{(2\pi)^s\cos(\pi s/2)}{l^{1-s}\sqrt{\pi}}\frac{\Gamma(k-s/2)\Gamma(k+\frac{1}{2}-s/2)}{\Gamma(k+s/2)\Gamma(k-1/2+s/2)}\Gamma(s-\frac{1}{2})L_0^{N}(s).
\end{align*}
Let
\begin{align*}
    \mathcal{E}(l,N,s):=\Sigma_>(l,N,s)+\Sigma_<(l,N,s)+R_0(l,N,s),
\end{align*}
where
\begin{align*}
    \Sigma_>(l,N,s)=\frac{\pi^{s}\cos(\pi s/2)}{l\sqrt{\pi}}\sum_{\substack{n>2l}}L^{N}_{n^2-4l^2}(s)n^{s}\Psi_k\left ( s,\left ( \frac{2l}{n} \right )^2  \right ),
\end{align*}
\begin{align*}
    \Sigma_<(l,N,s)=\frac{(2\pi)^s\sin(\pi s/2)}{l^{1-s}\sqrt{\pi}}\sum_{\substack{n<2l}}L^{N}_{n^2-4l^2}(s)\Phi_k\left ( s,\left ( \frac{n}{2l} \right )^2  \right ).
\end{align*}
and
\begin{align*}
    R_0(l,N,s)=\frac{(2\pi)^{s}i^{2k}}{2l^{1-s}}\frac{\Gamma(k-s/2)}{\Gamma(k+s/2)}L^{N}_{-4l^2}(s).
\end{align*}
For $S_1$, since if $p\mid n$, we have $p^2\mid n^2$, together with $(l,p)=1$ and $p^2\mid q$, by Lemma \ref{kloosterman}, $S(l^2,n^2;q)=0$. Thus we can remove the coprime condition and get
\begin{align}\label{S1}
S_1=\Sigma_0(l,p^2,s)+\mathcal{E}(l,p^2,s),
\end{align}
and 
\begin{align}\label{T1}
    T_1=\Sigma_0(l,p,s)+\mathcal{E}(l,p,s)
\end{align}

We have the following lemma on $\Sigma_0(l,N,s)$.
\begin{lemma}\label{S1T1}\cite[Lemma 4.1]{balkanova2025}
    The following identity holds:
    \begin{align}
        \Sigma_0(l,p^2,1/2)=\frac{\log p}{\sqrt{l}}+(1-1/p)\mathrm{MT}(l),
    \end{align}
    \begin{align}
        \Sigma_0(l,p,1/2)=\frac{\log p}{\sqrt{l}}+(1-1/p)\mathrm{MT}(l).
    \end{align}
\end{lemma}

We have the following lemma on $\mathcal{E}(l,N,s)$.
\begin{lemma}\label{upperbound of E}\cite[Lemma 5.1, Lemma 5.2]{balkanova2025}
    For $(l,p)=1$ the following identity holds:
    \begin{align}
        \mathcal{E}(l,p,1/2)\ll \frac{l^{\frac{1}{2}+2\theta+\varepsilon}}{\sqrt{p}},
    \end{align}
    and 
    \begin{align}
        \mathcal{E}(l,p^2,1/2)\ll \min \left( \frac{l^{2k-1+\varepsilon}p^{2\theta}}{p^{2k+1/2}},\frac{l^{1/2+2\theta+\varepsilon}}{p^2}\right).
    \end{align}
\end{lemma}

\section{Proof of Theorem \ref{main thm}}\label{Proof of main Theorem}
By \eqref{1} and \eqref{11}, we have
\begin{align*}
    \sum_{f\in H_{2k}^{*}(N)}\omega_f\lambda_{f}(l^2)L(1/2,\sym^2 f)=S_1-\frac{1}{p-p^{-1}}S_2=S_1-\frac{1}{p-p^{-1}}T_1+\frac{1}{p-p^{-1}}T_2.
\end{align*}
By \eqref{S1}, \eqref{T1}, and Lemma \ref{S1T1}, we see that the above is 
\begin{align*}
    &\Sigma_0(l,p^2,1/2)+\mathcal{E}(l,p^2,1/2)-\frac{1}{p-p^{-1}}\left(\Sigma_0(l,p,1/2)+\mathcal{E}(l,p,1/2)\right)+\frac{1}{p-p^{-1}}T_2\\
    &=\frac{\log p}{\sqrt{l}}+(1-1/p)\mathrm{MT}(l)+\mathcal{E}(l,p^2,1/2)-\frac{1}{p-p^{-1}}\left(\frac{\log p}{\sqrt{l}}+(1-1/p)\mathrm{MT}(l)+\mathcal{E}(l,p,1/2)\right)+\frac{1}{p-p^{-1}}T_2.
\end{align*}
By Lemma \ref{upperbound of E}, \eqref{upperbound of T2}, we see that the above 
\begin{align*}
&=\left(1-\frac{1}{p-p^{-1}}\right)\left(\frac{\log p}{\sqrt{l}}+(1-1/p)\mathrm{MT}(l)\right)+O\left(\frac{l^{1/2+2\theta+\varepsilon}}{p^{3/2}}+\frac{l^{1/2+2\theta+\varepsilon}p^{2\theta+\varepsilon}}{p^{5/2}}+\min \left( \frac{l^{2k-1+\varepsilon}p^{2\theta}}{p^{2k+1/2}},\frac{l^{1/2+2\theta+\varepsilon}}{p^2}\right)\right).
\end{align*}

Since
\begin{align*}
    \min \left( \frac{l^{2k-1+\varepsilon}p^{2\theta}}{p^{2k+1/2}},\frac{l^{1/2+2\theta+\varepsilon}}{p^2}\right)\leq \frac{l^{1/2+2\theta+\varepsilon}}{p^2}\leq \frac{l^{1/2+2\theta+\varepsilon}}{p^{3/2}},
\end{align*}
the error term is $O(\frac{l^{1/2+2\theta+\varepsilon}}{p^{3/2}})$, which yields Theorem \ref{main thm}.

\section{Acknowledgements}
The author wants to thank Prof. Bingrong Huang for his advice and encouragement.

\addcontentsline{toc}{section}{参考文献}
\phantomsection

\bibliographystyle{abbrv}
\bibliography{reference}

\end{document}